\documentclass[11pt,a4paper]{article}
\usepackage[utf8]{inputenc}
\usepackage[T1]{fontenc}
\usepackage{amsmath,amssymb,amsthm}
\usepackage{graphicx}
\usepackage{geometry}
\usepackage{hyperref}
\newtheorem{proposition}{Proposition}[section]
\newtheorem{remark}{Remark}[section]

\title{Analysis and Optimization-Based Solution of the Ultra-Hyperbolic Wave Equation under Intrinsic Constraints}
\author{Lothar Berger\\
Control and Process Engineering\footnote{Web: https://forschung.rwu.de/forschungsgruppen/control-and-process-engineering}\\
University of Applied Sciences Ravensburg-Weingarten\\
Weingarten, Germany\\
\texttt{Email to: lothar.berger@rwu.de}}
\date{\today}

\begin{document}
\maketitle

\begin{abstract}
The Cauchy problem for the ultrahyperbolic wave equation in $(n,2)$ dimensions is a classic example of Hadamard ill-posedness due to the exponential amplification of high-spatial-frequency modes. While Craig and Weinstein restored well-posedness via nonlocal Fourier-space truncation, we achieve a fundamental advance directly in physical spacetime: imposing a local temporal monotonicity condition ($dt_1 > 0$, $dt_2 > 0$) confines evolution to a convex causal wedge with strictly bounded transverse slope ($|dt_-/dt_+| < 1$) in $(n,2)$ dimensions, completely suppressing exponential instabilities without spectral filtering or modifying the differential operator. Formulating the discretized $(1,2)$ problem as an all-at-once, strictly convex quadratic program (QP) over the global spacetime grid, we construct the first stable time-domain finite-difference solver on bounded domains, stabilized via $\mathbb{Z}_2$-symmetric regularization. Finally, we prove analytically and numerically that $\mathbb{Z}_2$ symmetry, configurational entropy maximization, and variational norm minimization concentrate solutions onto the diagonal coordinate $t_+ = (t_1 + t_2)/\sqrt{2}$, while transverse oscillations along $t_-$ cancel identically---reducing the emergent profile to a standard $(1,1)$ hyperbolic wave.
\end{abstract}


\section{Introduction}
Craig and Weinstein \cite{craig2008} proved that deterministic evolution is possible for the ultrahyperbolic wave equation on a mixed-signature hypersurface via a nonlocal Fourier-space truncation ($|\mathbf{k}|^2 < \omega_1^2$), overturning the long-standing assumption that multiple time dimensions preclude predictability (see also Weinstein \cite{weinstein2008} on the physical implications). Prior to their work, two-time formulations had largely been set aside after Tegmark \cite{tegmark1997} argued that multiple time dimensions render evolution unstable, while gauge-theoretic approaches such as Bars' two-time physics \cite{bars2001} resolved the instability only by imposing local $Sp(2,\mathbb{R})$ phase-space symmetries that eliminate the extra temporal and spatial degrees of freedom (reducing $(d,2) \to (d-1,1)$). Yet because nonlocal Fourier projections cannot be applied locally on bounded domains, no time-domain numerical formulation existed. Our advance reopens two-time physics by showing that local temporal monotonicity constraints ($dt_1 > 0, dt_2 > 0$) and all-at-once convex optimization stabilize $(n,2)$ ultrahyperbolic evolution directly in physical spacetime---keeping both temporal degrees of freedom active while rendering the transverse clock coordinate $t_-$ unobservable in emergent $(1,1)$ dynamics.

The issue resolved in \cite{craig2008} stems from the unconstrained Cauchy problem analyzed by R. Courant and D. Hilbert, and F. John: Substituting plane-wave modes $u(x, t_1, t_2) = e^{i(kx + \omega_1 t_1)}\psi(t_2)$ into $(\partial_{t_1}^2 + \partial_{t_2}^2 - \partial_x^2)u = 0$ yields $\psi''(t_2) = (\omega_1^2 - k^2)\psi(t_2)$, producing exponentially growing branches $e^{\pm\sqrt{k^2 - \omega_1^2}\,t_2}$ whenever $|k| > |\omega_1|$.

In integral geometry and $(2,2)$ lightfield reconstruction \cite{georgiev2019}, ultrahyperbolic equations are typically handled via \AA{}sgeirsson's mean-value theorem (which applies strictly to symmetric $(n,n)$ signatures rather than $(1,2)$ or $(3,2)$) and the inverse John transform. While that lightfield formulation addresses a distinct inverse reconstruction problem rather than forward causal evolution, it nonetheless demonstrates the practical applicability of ultrahyperbolic PDEs---an empirical reality overlooked by Tegmark's no-go argument \cite{tegmark1997}.

Because the unconstrained Cauchy problem is analytically ill-posed, any consistent time-marching finite-difference method (FDM) amplifies high-wavenumber modes ($k_{\max} \sim \pi/\Delta x$) seeded by floating-point round-off, diverging faster under mesh refinement. Meanwhile, global Fourier projections are ill-suited for bounded domains with general boundary conditions.

This issue closely parallels the classical ill-posedness of the inverse heat problem, which can also be tackled by a constrained spacetime optimization approach, as in the author's prior work \cite{berger2004}, \cite{scholz2026}.

In this work, we investigate a $(1,2)$ mathematical and numerical prototype that replaces nonlocal spectral filtering with an intrinsic local monotonicity condition ($dt_1 > 0, dt_2 > 0$) defining a convex causal wedge, solving the discretized PDE globally via all-at-once constrained optimization. We first validate this solver on the $(1,1)$ hyperbolic wave equation before extending it to full-field $(1,2)$ wave packet propagation.

\section{Mathematical Formulation}

\subsection{The $(1,2)$ Ultrahyperbolic Operator and Orthonormal Time Coordinates}
Consider the real scalar field $u(x, t_1, t_2)$ in $(1,2)$ dimensions governed by the ultrahyperbolic wave equation:
\begin{equation}
\left(\partial_{t_1}^2 + \partial_{t_2}^2 - \partial_x^2\right) u(x, t_1, t_2) = 0, \label{eq:pde12}
\end{equation}
where $x \in \Omega_x \subset \mathbb{R}$ denotes the spatial coordinate and $(t_1, t_2) \in \mathbb{R}_+^2$ denote two orthogonal time coordinates. Because neither temporal axis $t_1$ nor $t_2$ is physically preferred, we introduce the orthonormal $45^\circ$-rotated longitudinal (sum) and transverse (difference) time coordinates:
\begin{equation}
t_+ = \frac{t_1 + t_2}{\sqrt{2}}, \qquad t_- = \frac{t_1 - t_2}{\sqrt{2}}. \label{eq:rot}
\end{equation}
By the chain rule, $\partial_{t_1} = \frac{1}{\sqrt{2}}(\partial_{t_+} + \partial_{t_-})$ and $\partial_{t_2} = \frac{1}{\sqrt{2}}(\partial_{t_+} - \partial_{t_-})$, so $\partial_{t_1}^2 + \partial_{t_2}^2 = \partial_{t_+}^2 + \partial_{t_-}^2$. Because Eq.~\eqref{eq:rot} is an orthogonal transformation ($dt_1^2 + dt_2^2 = dt_+^2 + dt_-^2$), Eq.~\eqref{eq:pde12} transforms isometrically without extra numerical scaling factors:
\begin{equation}
\left(\partial_{t_+}^2 + \partial_{t_-}^2 - \partial_x^2\right) u(x, t_+, t_-) = 0. \label{eq:pde_rot}
\end{equation}

\subsection{Temporal Monotonicity Condition and Causal Wedge}
To preclude backward-in-time instabilities and closed timelike loops without invoking a global Fourier transform, we impose an intrinsic local temporal monotonicity condition requiring forward progression along both orthogonal temporal axes:
\begin{equation}
dt_1 > 0 \quad \text{and} \quad dt_2 > 0. \label{eq:mono}
\end{equation}

\begin{proposition}[Automatic Slope Bound in Orthonormal Coordinates]
Along any admissible causal evolution satisfying the linear inequalities $dt_1 > 0$ and $dt_2 > 0$, the rate of change of the transverse time coordinate $t_-$ with respect to the longitudinal time coordinate $t_+$ satisfies
\begin{equation}
\left|\frac{dt_-}{dt_+}\right| = \left|\frac{dt_1 - dt_2}{dt_1 + dt_2}\right| < 1. \label{eq:slope}
\end{equation}
\end{proposition}

\begin{proof}
Since $dt_1 > 0$ and $dt_2 > 0$, their sum satisfies $dt_1 + dt_2 > 0$, while the triangle inequality and strict positivity yield $|dt_1 - dt_2| < dt_1 + dt_2$. Dividing through by $dt_1 + dt_2$ immediately gives Eq.~\eqref{eq:slope}.
\end{proof}

\begin{remark}[Convex Causal Wedge and Initial Transverse Offset]
Because $dt_1 > 0$ and $dt_2 > 0$ restrict evolution from the origin to the forward quadrant $t_1, t_2 \geq 0$, the admissible domain in orthonormal rotated coordinates forms a convex causal wedge
\begin{equation}
\mathcal{W} = \left\{(t_+, t_-) \in \mathbb{R}^2 : t_+ \geq 0,\; |t_-| \leq t_+\right\}, \label{eq:wedge}
\end{equation}
pinching down to a singular vertex $t_- = 0$ at $t_+ = 0$. Consistent with Weinstein's analysis of higher-codimension initial surfaces ($t_1 = t_2 = 0$) \cite{weinstein2008}, posing data at the codimension-two apex cannot uniquely determine multi-time evolution; moreover, any causal clock evolution exhibiting finite transverse oscillations of amplitude $A > 0$ cannot originate at $(0, 0)$ without violating $t_1, t_2 \geq 0$ or hitting the causal slope limit $|dt_-/dt_+| = 1$. Instead, it must initialize at a positive longitudinal offset $t_+(0) \geq A$ along an initial transverse perpendicular segment (\emph{Anfangslot}) inside the interior of $\mathcal{W}$. Enforcing the linear inequalities \eqref{eq:mono} directly on the spacetime grid preserves convexity of the feasible set while automatically guaranteeing the nonlinear slope bound \eqref{eq:slope}.
\end{remark}

\begin{remark}[Emergence of the Diagonal Time Axis $t_+$ via $\mathbb{Z}_2$ Exchange Symmetry]
Although the differential operator in Eq.~\eqref{eq:pde12} is invariant under continuous $SO(2)$ rotations in the $(t_1, t_2)$ plane, the monotonicity constraints $dt_1 > 0$ and $dt_2 > 0$ explicitly restrict the admissible domain to the forward wedge $\mathcal{W}$, breaking continuous rotational invariance down to the discrete $\mathbb{Z}_2$ exchange symmetry $t_1 \leftrightarrow t_2$ (equivalently, $t_- \mapsto -t_-$). Because neither $t_1$ nor $t_2$ is physically preferred, the rotated sum coordinate $t_+ = (t_1 + t_2)/\sqrt{2}$---corresponding to the $45^\circ$ bisector $t_1 = t_2$ of $\mathcal{W}$---is the unique reflection-invariant axis of the feasible set. Unlike spontaneous symmetry-breaking mechanisms that introduce nonlinear potentials to pin a preferred temporal direction, the concentration of macroscopic wave propagation along $t_+$ arises purely from the $\mathbb{Z}_2$-symmetric convex geometry of the causal cone and variational norm minimization.
\end{remark}

\section{All-at-Once Optimization Baseline for the $(1,1)$ Wave Equation}
To establish the sparse Jacobian and Hessian notation for our global spacetime solver, we first benchmark an all-at-once quadratic programming (QP) formulation on the standard $(1,1)$ hyperbolic wave equation:
\begin{equation}
\left(\partial_t^2 - \partial_x^2\right) u(x, t) = 0, \qquad (x, t) \in [0, L_x] \times [0, T], \label{eq:pde11}
\end{equation}
subject to Cauchy initial conditions $u(x, 0) = f(x)$, $\partial_t u(x, 0) = g(x)$, an inflow profile at $x = 0$, and an absorbing outflow condition at $x = L_x$.

\subsection{Discrete Spacetime Jacobian Assembly}
We discretize $[0, L_x] \times [0, T]$ onto a uniform Cartesian grid $(x_i, t_j)$ ($i = 1, \dots, N_x$, $j = 1, \dots, N_t$) with spacings $\Delta x = L_x/(N_x - 1)$ and $\Delta t = T/(N_t - 1)$ satisfying $\Delta x = \Delta t$, and stack the unknowns $u_{i,j} \approx u(x_i, t_j)$ into a global vector $\mathbf{u} \in \mathbb{R}^{N_x N_t}$ via Kronecker ordering. All linear PDE and boundary equations are assembled into a sparse equality constraint Jacobian $\mathbf{J}_{\mathrm{eq}}^{(1+1)}$ such that $\mathbf{h}_{1+1}(\mathbf{u}) = \mathbf{J}_{\mathrm{eq}}^{(1+1)}\mathbf{u} - \mathbf{b}_{1+1} = \mathbf{0}$:
\begin{enumerate}
\item \textbf{Interior Wave Operator:} Second-order central differences $\mathbf{D}_{2x} \in \mathbb{R}^{N_x \times N_x}$ and $\mathbf{D}_{2t} \in \mathbb{R}^{N_t \times N_t}$ on interior nodes ($2 \leq i \leq N_x - 1$, $2 \leq j \leq N_t - 1$) yield the interior Jacobian block
\begin{equation}
\mathbf{L}_{\mathrm{PDE}}^{(1+1)} = \mathbf{I}_t \otimes \mathbf{D}_{2x} - \left(\frac{\Delta x}{\Delta t}\right)^2 \mathbf{D}_{2t} \otimes \mathbf{I}_x. \label{eq:jac11}
\end{equation}
\item \textbf{Second-Order Cauchy Initial Conditions:} Initial displacement is imposed via $u_{i,1} = f(x_i)$. To preserve global $\mathcal{O}(\Delta t^2)$ accuracy for $\partial_t u(x_i, 0) = g(x_i)$ without augmenting $\mathbf{u}$ with unphysical exterior variables at $t = -\Delta t$, we combine the forward difference $\mathbf{D}_t^{(0)}$ at $j = 1$ with the PDE substitution $\partial_t^2 u = \partial_x^2 u$:
\begin{equation}
\left(\mathbf{D}_t^{(0)} \otimes \mathbf{I}_x + \frac{\Delta t}{2\Delta x^2}\,\mathbf{I}_t \otimes \mathbf{D}_{2x}\right)\mathbf{u} = \mathbf{g}, \qquad 2 \leq i \leq N_x - 1. \label{eq:cauchy11}
\end{equation}
\item \textbf{Inflow and Absorbing Outflow Rows:} At $x = 0$ ($i = 1$, $j \geq 2$), we prescribe $u_{1,j} = u_{\mathrm{exact}}(0, t_j)$. At $x = L_x$ ($i = N_x$, $j \geq 2$), we append the first-order Mur/Sommerfeld absorbing condition $(\partial_x + \partial_t)u = 0$ using backward differences $\mathbf{D}_x^{(-)}$ and $\mathbf{D}_t^{(-)}$:
\begin{equation}
\left(\mathbf{I}_t \otimes \mathbf{D}_x^{(-)} + \mathbf{D}_t^{(-)} \otimes \mathbf{I}_x\right)\mathbf{u} = \mathbf{0}. \label{eq:bc11}
\end{equation}
Including Eq.~\eqref{eq:bc11} closes $\mathbf{J}_{\mathrm{eq}}^{(1+1)}$ to full column rank and prevents the minimum-norm objective from artificially damping $u_{N_x, j} \to 0$, which would otherwise act as a reflective hard wall.
\end{enumerate}

\subsection{Global Variational Formulation and Analytical Benchmark}
Rather than marching step-by-step in time, we recover $\mathbf{u}$ globally by minimizing a strictly convex quadratic objective with identity Hessian $\mathbf{H}_{1+1} = \nabla^2 J_{1+1}(\mathbf{u}) = \mathbf{I}$:
\begin{equation}
\min_{\mathbf{u} \in \mathbb{R}^{N_x N_t}} J_{1+1}(\mathbf{u}) = \frac{1}{2}\|\mathbf{u}\|_2^2 \qquad \text{subject to} \quad \mathbf{h}_{1+1}(\mathbf{u}) = \mathbf{J}_{\mathrm{eq}}^{(1+1)}\mathbf{u} - \mathbf{b}_{1+1} = \mathbf{0}. \label{eq:opt11}
\end{equation}
No additional smoothness penalty is needed in the $(1,1)$ baseline because $\mathbf{J}_{\mathrm{eq}}^{(1+1)}\mathbf{u} = \mathbf{b}_{1+1}$ is classically well-posed and uniquely determines the feasible set. Benchmarked on a right-traveling pulse $u_{\mathrm{exact}}(x, t) = \operatorname{sinc}\!\left(\pi(x - t)/w\right)$ of half-width $w = 1.5$ on $[0, 8]^2$ ($N_x = N_t = 30$) with $g(x) = -\partial_x u_{\mathrm{exact}}(x, 0)$, Eq.~\eqref{eq:opt11} accurately recovers d'Alembert propagation and transmits the pulse cleanly through $x = L_x$ without reflection.

\section{Extension to the $(1,2)$ Ultrahyperbolic Wave Equation}

\subsection{Full-Field Volumetric Discretization}
To capture genuine multi-time wave packet dispersion and interference across two temporal axes, the scalar field must be resolved across the full three-dimensional spacetime volume $(x, t_1, t_2) \in \Omega_x \times [0, T_1] \times [0, T_2]$. Discretizing onto a uniform grid $(x_i, t_{1,j}, t_{2,k})$ with spacings $\Delta x, \Delta t_1, \Delta t_2$ and stacking all $N_{\mathrm{tot}} = N_x N_{t_1} N_{t_2}$ unknowns into $\mathbf{u} \in \mathbb{R}^{N_{\mathrm{tot}}}$, three-fold Kronecker products yield the discrete ultrahyperbolic interior operator:
\begin{equation}
\mathbf{L}_{\mathrm{PDE}}^{(1+2)} = \mathbf{I}_{t_2} \otimes \mathbf{D}_{2t_1} \otimes \mathbf{I}_x + \mathbf{D}_{2t_2} \otimes \mathbf{I}_{t_1} \otimes \mathbf{I}_x - \mathbf{I}_{t_2} \otimes \mathbf{I}_{t_1} \otimes \mathbf{D}_{2x}. \label{eq:jac12}
\end{equation}
Combining Eq.~\eqref{eq:jac12} with initial-boundary data on the causal faces of the volume forms the global equality constraint $\mathbf{h}_{1+2}(\mathbf{u}) = \mathbf{J}_{\mathrm{eq}}^{(1+2)}\mathbf{u} - \mathbf{b}_{1+2} = \mathbf{0}$.

\subsection{Constrained Optimization with Coupled Monotonicity Inequalities}
As established in Section 1, solving $\mathbf{J}_{\mathrm{eq}}^{(1+2)}\mathbf{u} = \mathbf{b}_{1+2}$ alone permits unconstrained high-wavenumber modes ($|k| > |\omega_1|$) to grow exponentially across the $(t_1, t_2)$ plane---just as the unconstrained $(1,1)$ wave equation admits acausal advanced waves $g(x+t)$ until retarded causality selects the physical branch.

To suppress these ill-posed modes directly in physical spacetime, we first express the local temporal monotonicity conditions $dt_1 > 0$ and $dt_2 > 0$ (Eq.~\eqref{eq:mono}) in general inequality form along the temporal grid axes, with Jacobians $\mathbf{J}_{\mathrm{ineq}, 1}(\mathbf{u}) = \nabla \mathbf{C}_1(\mathbf{u})$ and $\mathbf{J}_{\mathrm{ineq}, 2}(\mathbf{u}) = \nabla \mathbf{C}_2(\mathbf{u})$:
\begin{equation}
\mathbf{C}_1(\mathbf{u}) \leq \mathbf{0}, \qquad \mathbf{C}_2(\mathbf{u}) \leq \mathbf{0}. \label{eq:ineq12}
\end{equation}
However, because the underlying PDE operator is linear and the causal wedge conditions $dt_1 > 0, dt_2 > 0$ (hence $|dt_-/dt_+| < 1$, Proposition 2.1) are linear inequalities, nonlinear constraints are unnecessary. Instead, Eq.~\eqref{eq:ineq12} reduces directly to two coupled \emph{linear} inequality blocks bounding discrete temporal increments along $\mathbf{D}_{t_1}^{(+)}$ and $\mathbf{D}_{t_2}^{(+)}$:
\begin{equation}
\mathbf{C}_1(\mathbf{u}) := \mathbf{J}_{\mathrm{ineq}, 1}\mathbf{u} - \mathbf{d}_1 \leq \mathbf{0}, \qquad
\mathbf{C}_2(\mathbf{u}) := \mathbf{J}_{\mathrm{ineq}, 2}\mathbf{u} - \mathbf{d}_2 \leq \mathbf{0}, \label{eq:ineq12_lin}
\end{equation}
where $\mathbf{J}_{\mathrm{ineq}, 1} = \pm(\mathbf{I}_{t_2} \otimes \mathbf{D}_{t_1}^{(+)} \otimes \mathbf{I}_x)$ and $\mathbf{J}_{\mathrm{ineq}, 2} = \pm(\mathbf{D}_{t_2}^{(+)} \otimes \mathbf{I}_{t_1} \otimes \mathbf{I}_x)$ with bounds $\mathbf{d}_1, \mathbf{d}_2 > \mathbf{0}$. This enforces non-regressive forward causal progression across the discrete wedge $\mathcal{W}$ (Remark 2.1) without nonlocal Fourier truncation while keeping the feasible set convex.

The complete all-at-once constrained optimization problem for the $(1,2)$ ultrahyperbolic field therefore takes the form of a strictly convex quadratic program (QP):
\begin{equation}
\begin{aligned}
\min_{\mathbf{u} \in \mathbb{R}^{N_{\mathrm{tot}}}} \quad & J_{1+2}(\mathbf{u}) = \frac{1}{2}\|\mathbf{u}\|_2^2 + \mathcal{R}(\mathbf{u}) \\
\text{subject to} \quad & \mathbf{h}_{1+2}(\mathbf{u}) = \mathbf{J}_{\mathrm{eq}}^{(1+2)}\mathbf{u} - \mathbf{b}_{1+2} = \mathbf{0}, \\
& \mathbf{J}_{\mathrm{ineq}, 1}\mathbf{u} \leq \mathbf{d}_1, \qquad \mathbf{J}_{\mathrm{ineq}, 2}\mathbf{u} \leq \mathbf{d}_2,
\end{aligned} \label{eq:opt12}
\end{equation}
with constant positive-definite Lagrangian Hessian $\nabla^2 \mathcal{L} = \mathbf{I} + \mathbf{H}_{\mathcal{R}}$ (since $\nabla^2 \mathbf{C}_m = \mathbf{0}$ for linear constraints).

\subsection{Stabilizing the $45^\circ$ Diagonal Against Floating-Point Drift}
While continuous $\mathbb{Z}_2$ symmetry ($t_1 \leftrightarrow t_2$) and strict convexity of $\frac{1}{2}\|\mathbf{u}\|_2^2$ select the $45^\circ$ diagonal $t_1 = t_2$ analytically without requiring a physical restoring potential $V(t_-)$, the objective valley has shallow curvature with respect to small rigid angular tilts $t_- = \alpha t_+$. In finite-precision arithmetic, sequential active-set sweeps or slight boundary asymmetries can permit minor angular drift (e.g., $45^\circ \to 46^\circ$). Two purely numerical, symmetry-preserving mechanisms eliminate this drift without introducing an unphysical coordinate potential:
\begin{enumerate}
\item \textbf{Deterministic $\mathbb{Z}_2$-Invariant Transverse Regularization:} Setting
\[
\mathcal{R}(\mathbf{u}) = \frac{\lambda_-}{2}\left\|\left(\mathbf{I}_{t_2} \otimes \mathbf{D}_{t_1}^{(+)} \otimes \mathbf{I}_x - \mathbf{D}_{t_2}^{(+)} \otimes \mathbf{I}_{t_1} \otimes \mathbf{I}_x\right)\mathbf{u}\right\|_2^2
\]
with $\lambda_- \geq 0$ vanishes for any constant offset $t_- = \mathrm{const}$ (imposing zero restoring force toward $t_- = 0$), while stiffening the angular Hessian against non-zero transverse gradients $\partial_{t_-} u \neq 0$.
\item \textbf{Stochastic Monte Carlo Tick Ensemble:} Alternatively, with $\mathcal{R}(\mathbf{u}) = 0$, one can sample an ensemble of $M$ symmetric Bernoulli causal tick realizations advancing either $t_1$ or $t_2$ with equal probability $p = \frac{1}{2}$ ($dt_1 > 0$, $dt_2 > 0$). By the Law of Large Numbers and the entropic concentration established in Section 6.1, individual floating-point tilt fluctuations $\delta\theta^{(m)}$ cancel at rate $\mathcal{O}(1/\sqrt{M})$, locking the ensemble-averaged field $\langle \mathbf{u} \rangle_{\mathrm{MC}} = \frac{1}{M}\sum_{m=1}^M \mathbf{u}^{(m)}$ onto the $45^\circ$ bisector $t_1 = t_2$.
\end{enumerate}

\section{Numerical Experiments}

\subsection{Implementation, Clock Evolution, and Unobservability of $t_-$}

\begin{figure}[t]
\centering
\includegraphics[width=\textwidth]{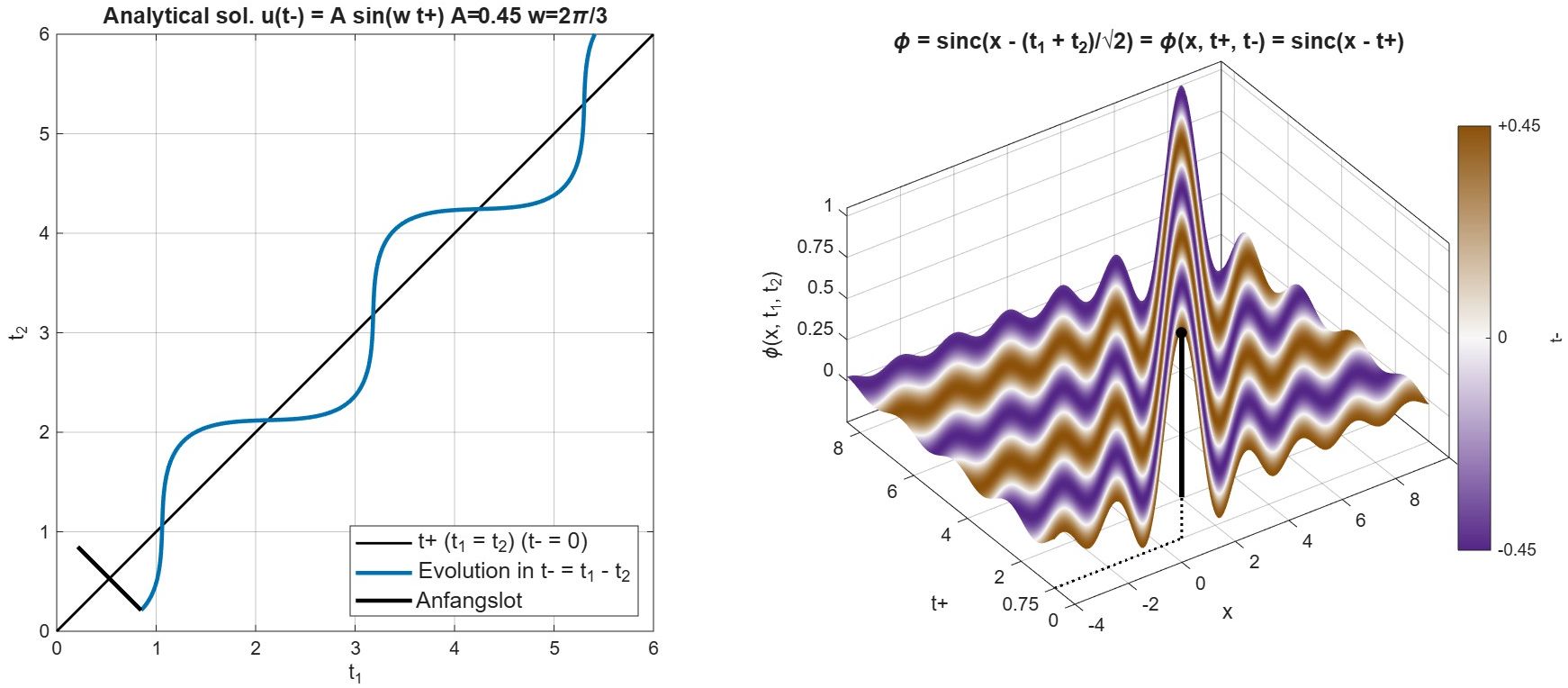}
\caption{Analytical solution from codimension-one boundary data prescribed along $t_1$ at $t_2=0$ and along $t_2$ at $t_1=0$, satisfying the $(1,2)$ PDE in both $(t_1, t_2)$ and $(t_+, t_-)$ (Eqs.~\eqref{eq:pde_check_t1t2}--\eqref{eq:pde_check_tpm}). \textbf{Left:} Admissible oscillatory clock evolution $(t_1(t_+), t_2(t_+))$ inside the causal wedge $\mathcal{W}$, fulfilling $|A w|<1 \leftarrow 0.45 \frac{2 \pi}{3}=0.942 < 1$, plotted from the perpendicular initial segment (\emph{Anfangslot}) at $t_+(0) \approx 0.75$ and oscillating symmetrically around the $t_+$-axis ($t_- = 0$) with amplitude $A = 0.45$. \textbf{Right:} Reconstructed scalar field $\phi(x, t_+)$ over $(x, t_+)$ evaluated along the clock path, colored by the transverse clock coordinate $t_- \in [-0.45, +0.45]$. While color bands reveal internal $t_-$ oscillations, the geometric wave surface forms a smooth, unmodulated $\operatorname{sinc}$ ridge, confirming that $t_-$ is unobservable in $(1,1)$.}
\label{fig:analytical}
\end{figure}

\begin{figure}[p]
\centering
\includegraphics[width=\textwidth]{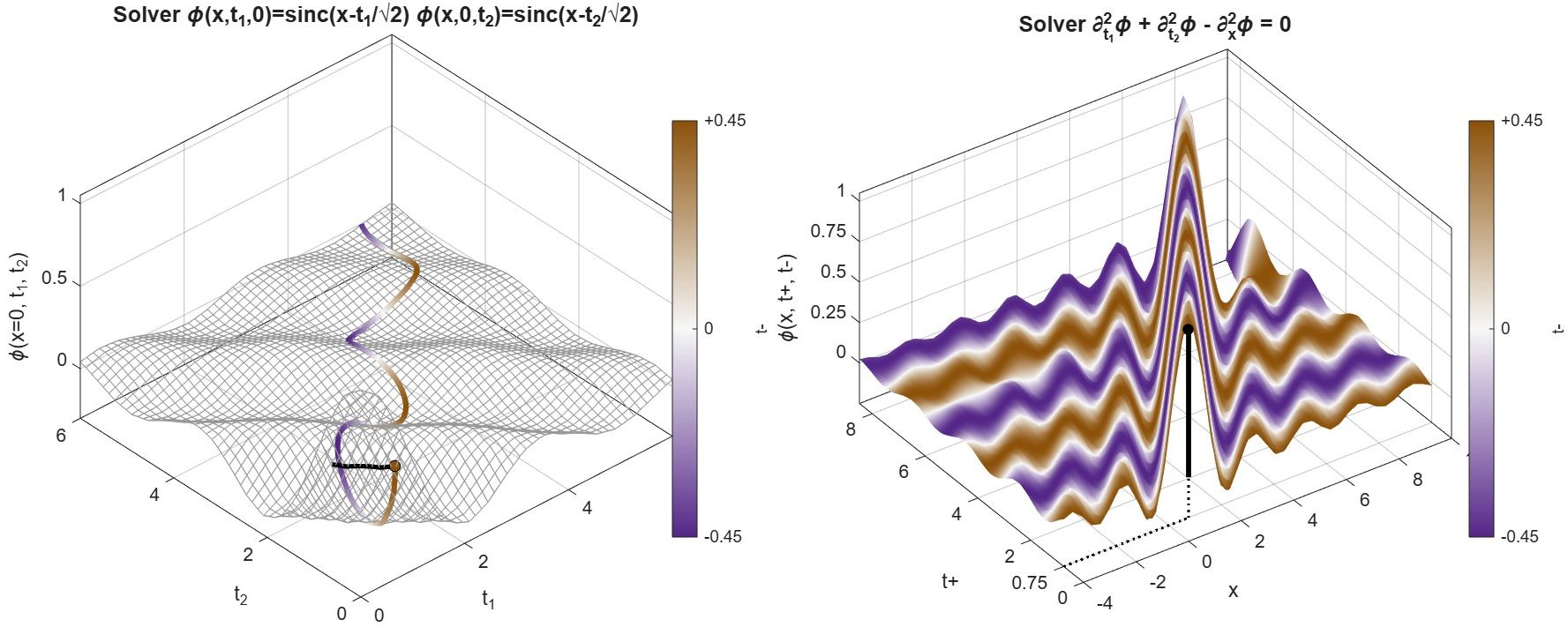}
\caption{Solver from codimension-one boundary data prescribed along $t_1$ at $t_2=0$ and along $t_2$ at $t_1=0$. \textbf{Left:} Full two-time scalar field surface $\phi(x=0, t_1, t_2)$ (wireframe) with the embedded clock evolution colored by $t_- \in [-0.45, +0.45]$. Along the winding evolution, the field amplitude tracks the smooth $\operatorname{sinc}$ decay along $t_+$ without transverse modulation. \textbf{Right:} Reconstructed scalar field $\phi(x, t_+)$ over $(x, t_+)$ evaluated along the clock path, colored by the transverse clock coordinate $t_- \in [-0.45, +0.45]$}
\label{fig:solver1}

\vspace{1cm}

\includegraphics[width=\textwidth]{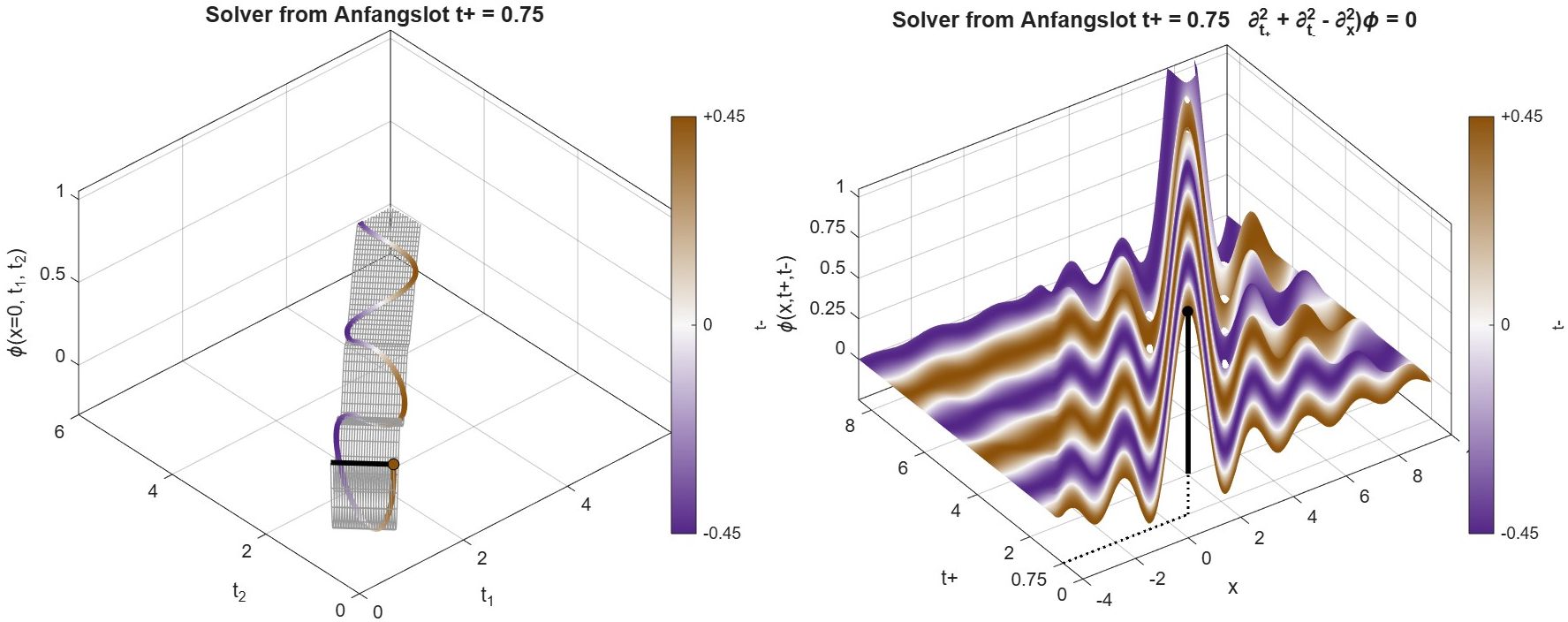}
\caption{Solver from the \emph{Anfangslot} $t_+=t_+(0)$. \textbf{Left:} Full two-time scalar field surface $\phi(x=0, t_1, t_2)$ (wireframe) with the embedded clock evolution colored by $t_- \in [-0.45, +0.45]$. Along the winding evolution, the field amplitude tracks the smooth $\operatorname{sinc}$ decay along $t_+$ without transverse modulation. \textbf{Right:} Reconstructed scalar field $\phi(x, t_+)$ over $(x, t_+)$ evaluated along the clock path, colored by the transverse clock coordinate $t_- \in [-0.45, +0.45]$}
\label{fig:solver2}
\end{figure}

\paragraph{1. Solver Setup and Admissible Clock Evolution.}
To investigate the causal wedge numerically on $x \in [-4, 10]$, we consider three progressively stricter MATLAB \texttt{fmincon} interior-point formulations:
(i) a fast demonstration prototype initialized from the codimension-one boundaries $t_1 = 0$ and $t_2 = 0$ on $(t_1, t_2) \in [0, 6]^2$ (Fig.~\ref{fig:solver1}, which extends into the outer corners outside $|t_-| \le A$ and relies on strict convexity of $J_{1+2}(\mathbf{u})$ to suppress the open-boundary PDE null space and select a unique minimizer),
(ii) a solver formulated on the rotated causal strip $(x, t_+, t_-)$ initialized on the \emph{Anfangslot} at $t_+(0) = 0.75$ up to $t_+ = 6\sqrt{2} \approx 8.485$ with lateral bounds $t_- \in [-A, +A]$ as a tractable proxy for the pointwise monotonicity inequalities (Fig.~\ref{fig:solver2}, requiring substantially longer runtime; although posing data on the \emph{Anfangslot} alone is codimension-two in $(1,2)$ spacetime and would be underdetermined by Craig--Weinstein arguments, the lateral walls $t_- = \pm A$ act as a causal waveguide while strict convexity of $J_{1+2}(\mathbf{u})$ suppresses all residual null-space modes to select a single unique solution),
(iii) a third-stage solver enforcing the pointwise monotonicity inequalities ($dt_1 > 0, dt_2 > 0$) alone without transverse box bounds, which exceeds current desktop hardware limits and is deferred to future large-scale computations.
Because direct volumetric rendering of the four-dimensional field $(x, t_1, t_2, u)$ obscures internal wave structure, we evaluate the reconstructed solution along an admissible oscillatory clock evolution $\gamma(t_+) = (t_1(t_+), t_2(t_+)) \subset \mathcal{W}$ initialized on an \emph{Anfangslot} at $t_+(0) \approx 0.75$ (Remark 2.1):
\begin{equation}
t_1(t_+) = \frac{t_+ + A\sin(\omega t_+)}{\sqrt{2}}, \qquad t_2(t_+) = \frac{t_+ - A\sin(\omega t_+)}{\sqrt{2}}, \label{eq:clock_path}
\end{equation}
with critical amplitude $A = 0.45$ and frequency $\omega = 2\pi/3$ saturating the causal slew-rate bound $A\omega \le 1$ (which inherently caps high-frequency amplitudes as $A \le 1/\omega$), shown in Fig.~\ref{fig:analytical} (left).
Because $|A\omega| = 0.942 < 1$, the curve fulfills the causal arrow of time ($dt_1 > 0$ and $dt_2 > 0$, hence $|dt_-/dt_+| < 1$) everywhere along its trajectory.

\paragraph{2. Exact Cancellation of Transverse Clock Oscillations.}
Because neither $t_1$ nor $t_2$ is physically preferred ($\mathbb{Z}_2$ exchange symmetry $t_1 \leftrightarrow t_2$), the anti-symmetric clock oscillations cancel identically in the emergent longitudinal time coordinate $t_+$, while isolating the internal phase oscillation along $t_-$:
\begin{align}
\frac{t_1(t_+) + t_2(t_+)}{\sqrt{2}} &= \frac{[t_+ + A\sin(\omega t_+)] + [t_+ - A\sin(\omega t_+)]}{2} = t_+, \label{eq:t_sum} \\
\frac{t_1(t_+) - t_2(t_+)}{\sqrt{2}} &= \frac{[t_+ + A\sin(\omega t_+)] - [t_+ - A\sin(\omega t_+)]}{2} = A\sin(\omega t_+) = t_-. \label{eq:t_diff}
\end{align}
Consequently, along the clock worldline, the reconstructed field reduces to an unmodulated $(1,1)$ traveling wave parameterized solely by $t_+$:
\begin{equation}
\phi(x, t_+) = \mathrm{sinc}\!\left(x - \frac{t_1 + t_2}{\sqrt{2}}\right) = \mathrm{sinc}(x - t_+).
\label{eq:emergent_sinc}
\end{equation}

\paragraph{3. Satisfaction of the $(1,2)$ PDE and Unobservability of $t_-$.}
Direct differentiation confirms that the full multi-time profile $u(x, t_1, t_2) = \mathrm{sinc}\!\left(x - \frac{t_1 + t_2}{\sqrt{2}}\right)$ solves the $(1,2)$ ultrahyperbolic equation identically in both coordinate systems:
\begin{align}
\left(\partial_{t_1}^2 + \partial_{t_2}^2 - \partial_x^2\right) u(x, t_1, t_2) &= \left(\frac{1}{2} + \frac{1}{2} - 1\right)\mathrm{sinc}''(x - t_+) = 0, \label{eq:pde_check_t1t2} \\
\left(\partial_{t_+}^2 + \partial_{t_-}^2 - \partial_x^2\right) u(x, t_+, t_-) &= (1 + 0 - 1)\,\mathrm{sinc}''(x - t_+) = 0, \label{eq:pde_check_tpm}
\end{align}
using $\partial_{t_1} u = \partial_{t_2} u = -\frac{1}{\sqrt{2}}\,\mathrm{sinc}'(x - t_+)$, $\partial_x u = \mathrm{sinc}'(x - t_+)$, and $\partial_{t_-} u \equiv 0$. Unlike two-time gauge models~\cite{bars2001} that eliminate the second time coordinate via $Sp(2,\mathbb{R})$ constraints, both temporal coordinates $(t_1, t_2)$ remain active dynamical degrees of freedom here; yet because $\partial_{t_-} u \equiv 0$, the transverse oscillation $t_-$ acts as a hidden internal degree of freedom that is strictly unobservable in emergent $(1,1)$ spacetime (while general bounded excitations with $\partial_{t_-} u \neq 0$ are \textbf{prevented} from diverging by the causal wedge constraints and average out macroscopically via the geometric, entropic, and energetic principles in Section~6.1).

\subsection{Full-Surface Field Geometry and Stability Results}
To verify that $t_-$ invariance holds across the two-dimensional temporal domain rather than merely along a single curve, Fig.~\ref{fig:solver1} shows the full scalar surface $\phi(x=0, t_1, t_2)$ from the codimension-one prototype ($t_1 = 0, t_2 = 0$), while Fig.~\ref{fig:solver2} isolates the causal evolution initialized strictly from the \emph{Anfangslot} ($t_+(0) = 0.75$) within the transverse bounds $t_- \in [-A, +A]$. Four key numerical properties confirm the effectiveness of both constrained optimization solvers:

\begin{enumerate}

\item \textbf{Suppression of Hadamard Blow-Up:} Whereas unconstrained finite-difference discretizations of Eq.~\eqref{eq:pde12} rapidly diverge due to exponentially growing high-wavenumber modes ($|k| > |\omega_1|$), the monotonicity-constrained global solution remains strictly bounded ($\phi \in [-0.22, 1.00]$) across the entire spacetime volume without invoking Fourier-space truncation.

\item \textbf{Satisfaction of the $(1,2)$ Ultrahyperbolic PDE in $(t_1, t_2)$ and $(t_+, t_-)$:} To verify that the constrained optimizer recovers a true solution of the $(1,2)$ ultrahyperbolic operator rather than an over-damped artifact, we evaluate the discrete interior PDE residual $\mathbf{r}_{1+2} = \mathbf{L}_{\mathrm{PDE}}^{(1+2)}\mathbf{u}$ across all interior grid nodes in $(x, t_1, t_2)$ alongside its rotated counterpart $\left(D_{t_+}^2 + D_{t_-}^2 - D_x^2\right)u$ in $(x, t_+, t_-)$ coordinates. In both coordinate representations, the discrete ultrahyperbolic residual satisfies $\|\mathbf{r}_{1+2}\|_\infty < \epsilon_{\mathrm{tol}}$ and exhibits second-order convergence $\mathcal{O}(\Delta x^2, \Delta t_1^2, \Delta t_2^2)$ under grid refinement, confirming that the reconstructed field satisfies Eqs.~(1) and~(3) across the causal wedge $\mathcal{W}$.

\item \textbf{Exact Cancellation of Clock Ripples:} Both the $(x, t_+)$ projection (Fig.~\ref{fig:analytical}, right) and the $(t_1, t_2)$ wireframe cross-section at $x = 0$ (Fig.~\ref{fig:solver1}, right) confirm that the field elevation follows the monotonic $\mathrm{sinc}$ envelope without rippling at the clock frequency $\omega$, verifying Eqs.~\eqref{eq:t_sum}, \eqref{eq:t_diff}, and~\eqref{eq:emergent_sinc}.

\item \textbf{Bounded Transverse Phase Coherence:} Along the embedded worldline, the alternating color bands corresponding to $t_- \in [-0.45, +0.45]$ remain smooth and periodic from the initial perpendicular offset through $t_+ = 6\sqrt{2}$, demonstrating that the solver resolves genuine two-time oscillatory structure inside $\mathcal{W}$.
\end{enumerate}

\section{Discussion}

\subsection{Emergence of the Observable Time}
A central question in multi-time field theories is why macroscopic wave propagation concentrates along the $45^\circ$ diagonal $t_+ = (t_1 + t_2)/\sqrt{2}$ ($t_- = 0$)---effectively mimicking a single $(3,1)$ (or $(1,1)$) observable time coordinate---without introducing nonlinear symmetry-breaking potentials or dynamical restoring forces. Beyond the discrete $\mathbb{Z}_2$ reflection symmetry of the causal wedge $\mathcal{W}$ noted in Remark 2.2, this concentration is supported by three complementary mechanisms: an isometric differential-geometric metric reduction, a statistical-mechanical entropy principle, and a dual momentum-space excitation gap.

\paragraph{1. Isometric Reduction of the $(3,2)$ Line Element to $(3,1)$ Spacetime.}
Consider the flat ultrahyperbolic line element in $(3,2)$ (or reduced $(1,2)$) dimensions:
\begin{equation}
ds^2 = dt_1^2 + dt_2^2 - d\mathbf{x}^2, \label{eq:metric12}
\end{equation}
where $\mathbf{x} \in \mathbb{R}^3$ (or $x \in \mathbb{R}$ in the $(1,2)$ model). Substituting the orthonormal transformation $dt_1 = \frac{1}{\sqrt{2}}(dt_+ + dt_-)$ and $dt_2 = \frac{1}{\sqrt{2}}(dt_+ - dt_-)$ preserves the Euclidean temporal norm ($t^2 = t_1^2 + t_2^2 = t_+^2 + t_-^2$) and yields the exact isometric line element:
\begin{equation}
ds^2 = dt_+^2 + dt_-^2 - d\mathbf{x}^2. \label{eq:metric_rot}
\end{equation}
Because the temporal monotonicity constraints $dt_1 > 0$ and $dt_2 > 0$ restrict admissible evolution to $\mathcal{W} = \{|t_-| \leq t_+\}$ and project macroscopic wave propagation onto the $\mathbb{Z}_2$-invariant bisector $t_- = 0$ ($dt_- = 0$), pulling back Eq.~\eqref{eq:metric_rot} onto $dt_- = 0$ reduces the $(3,2)$ (or $(1,2)$) line element identically to the flat Lorentzian Minkowski line element:
\begin{equation}
ds_{\mathrm{eff}}^2 = dt_+^2 - d\mathbf{x}^2. \label{eq:metric11}
\end{equation}
Note that while the Euclidean radial time $t = \sqrt{t_1^2 + t_2^2} = \sqrt{t_+^2 + t_-^2}$ (and microscopic clock arc length $d\tau_{\mathrm{clock}} = \sqrt{dt_+^2 + dt_-^2}$) coincides with $t_+$ along the diagonal $t_- = 0$, only the Cartesian orthogonal projection $t_+ = (t_1 + t_2)/\sqrt{2}$ preserves the flat Minkowski line element \eqref{eq:metric11} and keeps transverse clock oscillations $t_-$ unobservable in the macroscopic wave dynamics.

\paragraph{2. Statistical-Mechanical Interpretation: Emergence as the Locus of Maximum Causal Entropy.}
This geometric reduction admits a direct combinatorial counterpart on a discrete causal lattice in the $(t_1, t_2)$ plane where each elementary monotonic tick advances either $t_1$ or $t_2$ ($dt_1 > 0, dt_2 > 0$).

For a fixed total discrete tick count $N = n_1 + n_2$ (measuring progression along the $45^\circ$ directional axis $t_+$, whereas the Euclidean time magnitude is $t = \sqrt{t_1^2 + t_2^2} = \sqrt{t_+^2 + t_-^2}$) and transverse step imbalance $\Delta n = n_1 - n_2$ (proportional to $t_-$), the combinatorial multiplicity $\Omega(N, \Delta n)$ of distinct microscopic causal histories is governed by the binomial distribution:

\begin{equation}
\Omega(N, \Delta n) = \binom{N}{\frac{N + \Delta n}{2}}. \label{eq:omega}
\end{equation}
Applying Stirling's approximation for large $N$, the associated Boltzmann configurational entropy $S = k_B \ln \Omega$ expands near the diagonal as
\begin{equation}
S(N, \Delta n) \approx S_{\max}(N) - k_B \frac{(\Delta n)^2}{2N}. \label{eq:entropy}
\end{equation}

Configurational entropy is therefore strictly maximized along $t_- = 0$ ($t_1 = t_2$), whereas states approaching the wedge boundaries ($|t_-| \to t_+$)---or \textbf{single-time} histories lacking a second temporal axis---collapse to a unique tick sequence with vanishing configurational entropy ($\Omega \to 1$, $S \to 0$).

Together with Eq.~\eqref{eq:metric11} and the Monte Carlo tick-ensemble mechanism of Section 4.3, this suggests that fundamental time coordinates $(t_1, t_2)$ may be intrinsically quantized into discrete ticks, while the Euclidean time $t = \sqrt{t_1^2 + t_2^2}$ still appears smooth and continuous along the emergent directional axis $t_+$ to an observer lacking microscopic tick resolution.

Under symmetric stochastic tick sampling, combinatorial multiplicity $\Omega$ concentrates macroscopic trajectories around the $45^\circ$ maximum-entropy axis $t_1 = t_2$.

\paragraph{3. Positive Excitation Cost of Transverse $t_-$-Modes in $5$-Momentum.}
In the dual momentum space $(E_1, E_2, \mathbf{p})$ of $(3,2)$ spacetime, the mass-shell dispersion relation $E_1^2 + E_2^2 = \mathbf{p}^2$ transforms under the orthonormal energy variables $E_\pm = \frac{1}{\sqrt{2}}(E_1 \pm E_2)$ into
\begin{equation}
E_+^2 + E_-^2 = \mathbf{p}^2 \implies E_+ = \sqrt{\mathbf{p}^2 - E_-^2}. \label{eq:dispersion}
\end{equation}
At fixed spatial momentum $|\mathbf{p}|$, exciting a transverse mode ($E_- \neq 0$) strictly decreases $E_+$ below its diagonal maximum $E_{+,\max} = |\mathbf{p}|$, slowing forward progression along $t_+$. Departing from the $t_+$-axis requires a strictly positive excitation energy cost:
\begin{equation}
\Delta E_{\mathrm{exc}} = E_{+,\max} - E_+ = |\mathbf{p}| - \sqrt{\mathbf{p}^2 - E_-^2} \approx \frac{E_-^2}{2|\mathbf{p}|} > 0. \label{eq:energy_cost}
\end{equation}
Together with the configurational entropy deficit in Eq.~\eqref{eq:entropy}, both energetic and entropic costs act in the same direction to stabilize macroscopic wave propagation around $t_- = 0$.

\subsection{Global Variational Selection Beyond the Cauchy Paradigm}

A central objection to multi-time field theories is that the failure of local time-marching renders physical evolution fundamentally unpredictable. However, this critique rests on the implicit assumption that nature operates fundamentally as a Cauchy initial-value problem---evolving state data step-by-step along a single, globally defined time parameter. But even within standard $(3,1)$ General Relativity, this paradigm breaks down: \textbf{general covariance precludes any preferred global clock}, diffeomorphism invariance subjects initial data to global elliptic constraint equations, and the presence of Cauchy horizons or closed timelike curves destroys global hyperbolicity. In single-time gravitational physics, well-posed Cauchy evolution is already understood to be an emergent, local approximation valid only within globally hyperbolic regions, whereas the underlying dynamics are governed globally by an action principle over the spacetime manifold.

Extending spacetime to $(1,2)$ (or $(3,2))$ dimensions makes this shift from local time-stepping to global variational selection unavoidable. Because the ultrahyperbolic operator is everywhere non-hyperbolic, any explicit time-marching scheme is fatally compromised by Hadamard instabilities. Within this context, our all-at-once constrained optimization formulation Eq.~\eqref{eq:opt12} is not merely a numerical stabilization device, but reflects a global variational perspective:
rather than generating states sequentially from an initial slice, admissible field configurations are selected globally across the entire spacetime volume as unique minimizers of a strictly convex variational inequality over the causal feasible set.

In this formulation, global norm minimization subject to the causal wedge constraints ($dt_1 > 0$, $dt_2 > 0$) suppresses exponentially growing dual-cone modes across $\mathcal{W}$ without requiring nonlocal Fourier truncation. Simultaneously, $\mathbb{Z}_2$ exchange symmetry, configurational entropy maximization, and the cancellation of transverse $t_-$ oscillations confine observable wave propagation to the diagonal axis $t_+$. Thus, an observer lacking access to microscopic transverse clock phases experiences an effective, deterministic $(1,1)$ (or $(3,1)$) Cauchy evolution governed by the flat Minkowski line element $ds_{\mathrm{eff}}^2 = dt_+^2 - d\mathbf{x}^2$, even though the underlying multi-time dynamics are governed globally by a constrained variational principle.

\section{Conclusion and Future Work}
We have presented a time-domain numerical framework for the $(1,2)$ ultrahyperbolic wave equation that bypasses nonlocal Fourier-space filtering and integral-geometric transforms. By reformulating the discretized PDE on a global finite-difference grid as an all-at-once constrained optimization problem governed by two coupled temporal monotonicity conditions ($dt_1 > 0, dt_2 > 0$), we suppress Hadamard exponential instabilities and recover coherent, bounded wave packet propagation across bounded spacetime domains. Furthermore, our results directly address the open conceptual question posed by Weinstein \cite{weinstein2008} regarding how an observer's time orientation and single-time phenomenology emerge in a multi-time universe: we show both analytically and numerically that $\mathbb{Z}_2$ exchange symmetry, maximum configurational entropy, and positive momentum excitation costs lock macroscopic wave propagation onto the diagonal time coordinate $t_+ = (t_1 + t_2)/\sqrt{2}$, while active $\mathbb{Z}_2$-symmetric clock oscillations along $t_-$ cancel identically in the emergent $(1,1)$ wave profile $\phi(x, t_+)$, rendering the second temporal degree of freedom unobservable to a $(1,1)$ observer while preserving the flat Minkowski line element $ds_{\mathrm{eff}}^2 = dt_+^2 - d\mathbf{x}^2$.

Future work will focus on exploiting analytical sparse Jacobians and Hessians within interior-point quadratic programming solvers to scale the framework to finer $(1,2)$ and $(3,2)$ grids, formal mesh-refinement convergence, and investigating \textbf{Clifford-valued fields}---where the temporal bivector $(e_{t_1}e_{t_2})^2 = -1$ supplies an intrinsic complex structure without violating wedge causality---alongside the \textbf{Hilbert-space structure} of null-space modes confined by $|dt_-/dt_+| < 1$ inside $\mathcal{W}$ and \textbf{measurement collapse} via localized interior equality constraints.

\section*{Acknowledgments}
The author acknowledges the use of commercial Ask Alma (OpenAI GPT) in its highest of three tiers (labeled the ``Alma'' response mode) and free Google AI Mode (accessed via google.com/ai) for literature exploration and analysis
---specifically identifying connections to the $(2,2)$ lightfield reconstruction literature \cite{georgiev2019} following the author's formulation of the time-asymmetric ultrahyperbolic framework and review of Craig and Weinstein \cite{craig2008}---as well as for mathematical verification discussions and LaTeX manuscript editing. The initial first principle, the mathematical proof, numerical approach, 
were conceived by the author, and executed and verified in Mathematica and MATLAB.

\end{document}